\documentclass[preprint,12pt]{elsarticle}

\usepackage{amssymb}
\usepackage{amsmath}
\usepackage{amsthm}
\newtheorem{theorem}{Theorem}
\usepackage{subcaption}
\usepackage{float}

\begin{document}

\begin{frontmatter}

%% Title, authors and addresses

%% use the tnoteref command within \title for footnotes;
%% use the tnotetext command for theassociated footnote;
%% use the fnref command within \author or \affiliation for footnotes;
%% use the fntext command for theassociated footnote;
%% use the corref command within \author for corresponding author footnotes;
%% use the cortext command for theassociated footnote;
%% use the ead command for the email address,
%% and the form \ead[url] for the home page:
%% \title{Title\tnoteref{label1}}
%% \tnotetext[label1]{}
%% \author{Name\corref{cor1}\fnref{label2}}
%% \ead{email address}
%% \ead[url]{home page}
%% \fntext[label2]{}
%% \cortext[cor1]{}
%% \affiliation{organization={},
%%             addressline={},
%%             city={},
%%             postcode={},
%%             state={},
%%             country={}}
%% \fntext[label3]{}

\title{Inverse Coefficient Problem for the Reaction--Advection--Diffusion Equation with a Doubly Periodic Front}

%% use optional labels to link authors explicitly to addresses:
%% \author[label1,label2]{}
%% \affiliation[label1]{organization={},
%%             addressline={},
%%             city={},
%%             postcode={},
%%             state={},
%%             country={}}
%%
%% \affiliation[label2]{organization={},
%%             addressline={},
%%             city={},
%%             postcode={},
%%             state={},
%%             country={}}

%% ==================== Authors and affiliations ====================

\author{Xiatong Li\corref{cor1}}
\ead{be2312701251@gmail.com}

\author{Alexey A. Bykov}
\ead{abykovmsu@gmail.com}

\affiliation{organization={Department of Mathematics, Faculty of Physics, M.V. Lomonosov Moscow State University},
	addressline={Leninskie Gory, 1, bldg. 2},
	city={Moscow},
	postcode={119991},
	country={Russia}}

\cortext[cor1]{Corresponding author.}

%% Abstract

\begin{abstract}
	An asymptotic-numerical approach is developed to solve the inverse coefficient problem for a three-dimensional reaction--advection--diffusion equation with a doubly periodic front. Asymptotic analysis reduces the original problem to a front evolution equation in the form of a Hamilton--Jacobi equation, which explicitly relates the observed front geometry to the distribution of the imbalance drift velocity. Since the explicit inverse operator involves numerical differentiation, the reconstruction is highly ill-posed and severely amplifies measurement noise. To address this issue, a two-stage regularization framework combining total variation (TV) regularization with the alternating direction method of multipliers (ADMM) is proposed. Numerical experiments demonstrate that the proposed method achieves high accuracy and strong robustness to measurement noise. The framework provides a reliable tool for engineering diagnostics, such as reconstructing local combustion velocities from periodic flame fronts in liquid rocket engine chambers.
\end{abstract}

%% Keywords

\end{frontmatter}

%% Add \usepackage{lineno} before \begin{document} and uncomment 
%% following line to enable line numbers
%% \linenumbers

%% main text
%%

%% Use \section commands to start a section

\section{Introduction}
\label{sec:intro}

{\small
	\noindent \textbf{Abbreviations:} RAD -- Reaction--Advection--Diffusion; CS -- Contrast Structure; ITL -- Internal Transition Layer; TV -- Total Variation; ADMM -- Alternating Direction Method of Multipliers.
}

\vspace{0.5em}

The reaction--advection--diffusion (RAD) equation is a fundamental quasi-linear parabolic model that governs a wide class of transport and reaction processes in physics, chemistry, and biology \cite{Pao1992,Williams2018}. Under multistable nonlinearity, the RAD equation admits solutions with contrast structures (CS). A CS is characterized by narrow internal transition layers (ITLs) with steep gradients, separating regions of nearly constant concentration \cite{VBN1998}.

In many practical applications, such as flame propagation and pollutant dispersion, the primary observable is the geometry of the front line of the CS. The normal velocity of the front is determined by the local reaction imbalance, advective transport, and front curvature. Although modern optical diagnostic techniques can record the front position, direct measurement of the local reaction rate, represented by the imbalance drift velocity $W_{\text{disb}}(x,y)$, remains challenging. Consequently, reconstructing spatially inhomogeneous medium parameters from the observed front geometry constitutes an important and typically ill-posed inverse problem \cite{Lukyanenko2021}.

A particularly relevant engineering application of this formulation is the diagnostic analysis of combustion systems. For instance, optical diagnostic techniques such as phosphor thermometry have been used to resolve surface temperature fields during flame spread \cite{Burnford2024}. In modern liquid rocket engine chambers, propellants are injected through ordered arrays of coaxial injectors, inducing a spatially periodic flame structure. Recent experimental studies have identified local flame displacement as a fundamental mechanism driving high-frequency transverse instabilities in such combustors \cite{Park2024}. Reconstructing the local combustion velocity from the observed periodic flame front may therefore serve as a mathematical tool for analyzing these instabilities and optimizing injector head designs. However, most previous studies on inverse problems for the RAD equation have focused on two-dimensional formulations and have not fully addressed the numerical instability arising from measurement noise.

Inverse problems for partial differential equations are typically ill-posed and require regularization \cite{Colton1990}. For singularly perturbed RAD equations, asymptotic analysis provides an effective way to reduce the original high-dimensional problem to a lower-dimensional front evolution model \cite{Lukyanenko2019,Chaikovskii2022}. Nevertheless, the resulting inverse operator usually involves numerical differentiation of noisy front data, which strongly amplifies high-frequency perturbations. Classical smoothing or spline-based treatments, such as those used in \cite{Lukyanenko2019}, may become unstable under realistic noise levels. In particular, total variation (TV) regularization is well suited for recovering spatially inhomogeneous parameters with sharp spatial variations and has been shown to outperform classical Tikhonov models when the target exhibits discontinuities or piecewise-constant structures \cite{Umbricht2024}.

To address this difficulty, we consider a three-dimensional RAD equation with a doubly periodic front and aim to reconstruct the spatially inhomogeneous imbalance drift velocity $W_{\text{disb}}(x,y)$. The main contributions of this work are threefold. First, based on asymptotic analysis and periodicity conditions, we reduce the original three-dimensional problem to a two-dimensional front evolution problem, yielding a front evolution equation in the form of a Hamilton--Jacobi equation. Second, to overcome the ill-posedness caused by numerical differentiation, we develop a two-stage regularization strategy that combines total variation (TV) regularization with the alternating direction method of multipliers (ADMM). This strategy first stabilizes the computation of geometric derivatives via TV smoothing, and subsequently reconstructs the target coefficient using an ADMM-based solver. Compared with recent ADMM-based schemes for geometric inverse problems \cite{Rabago2024}, our framework is specifically tailored to handle the severe noise amplification arising from second-order numerical differentiation. Finally, the accuracy and noise robustness of the proposed approach are demonstrated through extensive numerical experiments on smooth doubly periodic fronts under various noise levels.

The remainder of this paper is organized as follows. Section~\ref{sec:direct_problem} formulates the direct problem and derives the asymptotic evolution of the front. Section~\ref{sec:inverse_problem} states the inverse problem and analyzes its ill-posedness. Section~\ref{sec:regularization} details the proposed two-stage regularization strategy and presents the corresponding numerical experiments. Finally, Section~\ref{sec:conclusion} concludes the paper.

\section{The Direct Problem}
\label{sec:direct_problem}

\subsection{Three-dimensional RAD equation with a small parameter}
We consider a singularly perturbed three-dimensional problem for the reaction--advection--diffusion (RAD) equation:
\begin{equation}
	\varepsilon u_t + \varepsilon (V_x u_x + V_y u_y + V_z u_z) = \varepsilon^2 \nabla\cdot(\kappa\nabla u) - f(u,x,y,z,\varepsilon),
	\label{eq:1}
\end{equation}
for $t>t_0=0$. The initial condition $u(x,y,z,t_0)=\psi_0(x,y,z)$ is chosen so that the solution exhibits a contrast structure (CS), and periodic boundary conditions are imposed in the $x$- and $y$-directions. Various finite difference and asymptotic methods have been developed to handle internal layers in pseudo-parabolic and inhomogeneous media \cite{Bykov2016, Bykov2019}, supported by fundamental asymptotic theories for partial differential equations \cite{Tikhonov1948, Vainberg1982}.

\subsubsection{Conditions on the source density function}
Let the source density function $f$ satisfy the following conditions:
\begin{itemize}
	\item[\textbf{C0}] $f(u,x,y,z,\varepsilon)=f_0(u,x,y,z)+\varepsilon f_1(u,x,y,z)$.
	\item[\textbf{C1}] There exist three smooth equilibrium surfaces $S_j$: $u=\varphi_j(x,y,z)$, $j=1,2,3$, with $\varphi_1<\varphi_2<\varphi_3$, on which $f_0=0$.
	\item[\textbf{C2}] In a neighborhood of each equilibrium surface, $f(u,x,y,z)=F_j(u-\varphi_j,x,y,z)$, with $F_j(0)=0$, $\partial_\omega F_1(0,x,y,z)>0$, $\partial_\omega F_3(0,x,y,z)>0$, and $\partial_\omega F_2(0,x,y,z)<0$.
	\item[\textbf{C3}] The imbalance functional and the advection velocity admit the expansions:
	\begin{equation}
		J(x,y,z)=\int_{\varphi_1}^{\varphi_3} f(u,x,y,z,\varepsilon)\,du = J_0+\varepsilon J_1+o(\varepsilon),
		\label{eq:imbalance}
	\end{equation}
	\begin{equation}
		\vec V = \vec V_0 + \varepsilon\vec V_1.
		\label{eq:advection}
	\end{equation}
\end{itemize}

\subsubsection{Initial conditions}
Let $G_{\text{start}} \subset D$ be a connected domain with a smooth boundary $\Gamma_{\text{start}} = \partial G_{\text{start}}$, such that the distance from $\Gamma_{\text{start}}$ to $\partial D$ is strictly positive. The initial condition is constructed by smoothing a discontinuous function $\tilde u_0(x,y,z)$, which takes the value $\varphi_3$ inside $G_{\text{start}}$ and $\varphi_1$ outside.

Using an averaging kernel $\omega_\varepsilon(r)$ supported in a ball of radius $\varepsilon$, the initial function is defined as:
\begin{equation}
	u_{\text{start}}(x,y,z) = 
	\int_{D} \omega_\varepsilon\bigl(|(x,y,z) - (x',y',z')|\bigr)\,
	\tilde u_0(x',y',z')\,dx'dy'dz'.
	\label{eq:start_smooth}
\end{equation}
The parameter $\varepsilon$ is assumed to be much smaller than $R_{\min}$, the smallest radius of curvature of $\Gamma_{\text{start}}$.

After a rapid relaxation process of duration $O(\varepsilon)$, a contrast structure forms, with the internal transition layer (ITL) located in the $O(\varepsilon)$-neighborhood of $\Gamma_{\text{start}}$. Under conditions C1--C3, this guarantees the existence of a CS-type solution for $t \in [t_0, t_1]$.

\subsection{Asymptotic series and local coordinates}
We seek the solution of problem \eqref{eq:1} in the form
\begin{equation}
	u(x,y,z,t,\varepsilon) = \tilde u(x,y,z,t,\varepsilon) + Q^{(\pm)}(\xi,\theta_1,\theta_2,\tau,\varepsilon) + \Pi(x,y,z,\varepsilon),
	\label{eq:10}
\end{equation}
where $\tilde u$ is the discontinuous solution of the degenerate equation, $Q^{(\pm)}$ are the internal transition layer functions, and $\Pi$ are the boundary layer functions. Here $\xi = s/\varepsilon$ is the stretched normal coordinate and $\tau = t/\varepsilon$ is the fast time. The front surface $\Gamma(t)$ is parameterized by $(\theta_1,\theta_2) \in [0,L_1]\times[0,L_2]$ under periodic boundary conditions.

The discontinuous solution $\tilde u$ of the degenerate equation ($\varepsilon=0$) equals $\varphi_3$ inside the domain $G_1(t)$ and $\varphi_1$ in the exterior domain $G_3(t)$, which are separated by $\Gamma(t)$. The transition layer functions $Q^{(\pm)}$ decay exponentially as $\xi \to \pm\infty$ and admit the expansion
\begin{equation}
	Q^{(\pm)} = \sum_{k=0}^{N} \varepsilon^k Q_k^{(\pm)}(\xi,\theta_1,\theta_2,\tau).
	\label{eq:12}
\end{equation}

In the local orthogonal coordinates $(s,\theta_1,\theta_2)$, the RAD equation \eqref{eq:1} is transformed, analogously to the two-dimensional case, into
\begin{equation}
	\begin{aligned}
		\varepsilon u_t + \varepsilon\bigl(A_1 V_s u_s &+ A_2 V_{\theta_1} u_{\theta_1} + A_3 V_{\theta_2} u_{\theta_2}\bigr) = \\
		& \kappa\varepsilon^2\Bigl(A_{11}u_{ss} + 2A_{12}u_{s\theta_1} + \cdots + A_{33}u_{\theta_2\theta_2} + B_1 u_s + \cdots\Bigr) \\
		&\quad - f_0(u,s,\theta_1,\theta_2) - \varepsilon f_1(u,s,\theta_1,\theta_2),
	\end{aligned}
	\label{eq:local_rad}
\end{equation}
where the metric coefficients $A_i$, $A_{ij}$, and $B_i$ are determined by the geometry of the surface.

\subsection{Zero-order problem and quasi-wave solution}
Using the standard slow--fast variable separation $s = \hat s + \varepsilon\xi$, $\theta_i = \hat\theta_i + \eta_i$, $t = \varepsilon\tau$ (where $\hat s$ and $\hat\theta_i$ denote the slow variables corresponding to the front surface coordinates, and $\eta_i$ are the scaled tangential coordinates), and retaining the leading $O(1)$ terms (with $\eta_1=\eta_2=0$), we obtain the zero-order problem:
\begin{equation}
	\begin{cases}
		u_\tau + V_s(\hat s,\hat\theta_1,\hat\theta_2) A_1 u_\xi = \kappa A_{11} u_{\xi\xi} - f_0(u,\hat s,\hat\theta_1,\hat\theta_2),\\
		u(-\infty,\tau) = \varphi_1(\hat s,\hat\theta_1,\hat\theta_2),\quad
		u(+\infty,\tau) = \varphi_3(\hat s,\hat\theta_1,\hat\theta_2).
	\end{cases}
	\label{eq:25}
\end{equation}

We seek the solution of \eqref{eq:25} in the form of a traveling quasi-wave $u(\xi,\tau) = w(\chi)$ with $\chi = \xi - W_0\tau$. Substituting this ansatz into \eqref{eq:25}, multiplying by $w_\chi$, and integrating over $\xi \in (-\infty, +\infty)$ yields the adjoint problem (solvability condition):
\begin{equation}
	\begin{cases}
		-\Theta_0 w_\chi = \kappa A_{11} w_{\chi\chi} - f_0(w),\\
		w(-\infty) = \varphi_1^+,\quad w(+\infty) = \varphi_3^-,
	\end{cases}
	\label{eq:27}
\end{equation}
where $\Theta_0 = W_0 - A_1 V_s$.

\begin{theorem}
	The constant $\Theta_0$ and the profile $w(\chi)$ are uniquely determined by \eqref{eq:27}.
\end{theorem}

The value $\Theta_0$ can be expressed explicitly as
\begin{equation}
	\Theta_0 = \left[\int_{-\infty}^{+\infty}(w_\chi)^2\,d\chi\right]^{-1} \int_{\varphi_1}^{\varphi_3} f_0(w)\,dw.
	\label{eq:31}
\end{equation}
Since the imbalance integral $J$ appears as a coefficient, $\Theta_0$ is proportional to $J$. Therefore, $\Theta_0$ is referred to as the \emph{zero-order imbalance drift velocity}.

\begin{proof}
	Applying the reduction of order $w_\chi = p(w)$ and $w_{\chi\chi} = p\,p_w$, we obtain
	\[
	-\Theta_0 p = \kappa A_{11} p p_w - f_0(w), \quad p(\varphi_1^+) = 0, \; p(\varphi_3^-) = 0.
	\]
	This boundary value problem, after separation of variables and integration, yields a unique monotonic profile $w(\chi)$ and a uniquely determined $\Theta_0$ given by \eqref{eq:31}. This result aligns with comprehensive reviews on transition layer theory \cite{Nefedov2021}, and rigorously generalizes classical front motion problems \cite{Nefedov2010} as well as the integration of first-order PDEs \cite{Gunter1934}.
\end{proof}

\subsection{First-order correction and normal velocity}
Collecting the first-order terms in the RAD equation in the comoving coordinates $(\tau,\xi)$, we obtain a linear inhomogeneous boundary value problem. On the right-hand side, the first-order velocity $\Theta_1$ appears, analogous to \eqref{eq:27}, along with an additional term expressed through the gradient of the source density function. As a result, the velocity of the ITL along the normal direction is explicitly derived as:
\begin{equation}
	W(\hat s,\hat\theta_1,\hat\theta_2,\vec n) = \Theta_0(\hat s,\hat\theta_1,\hat\theta_2) 
	+ A_1(V_{0,s} + \varepsilon V_{1,s}) + \varepsilon\Theta_1(\hat s,\hat\theta_1,\hat\theta_2) 
	- 2\kappa\Omega,
	\label{eq:20}
\end{equation}
where $\Omega$ is the mean curvature of the front surface. Unlike $\Theta_0$, this velocity depends on the direction of the normal. Here $V_{0,s}$ and $V_{1,s}$ denote the normal components of the advection velocities $\vec V_0$ and $\vec V_1$, respectively.

For the specific case considered in this work, the normal component of the front velocity, with $\Theta_0=0$ and $\vec V_0=0$, simplifies to:
\begin{equation}
	W_{n} = W_{\text{disb}}(x,y,z) + (\vec V_1 \cdot \vec n) - 2\kappa \Omega,
	\label{eq:normal_velocity}
\end{equation}
where $W_{\text{disb}}$ denotes the imbalance drift velocity, $\vec{V}_1$ is the first-order advection velocity, $\vec{n}$ is the normal to the front surface, $\Omega$ is the mean curvature, and $\kappa$ is the diffusion coefficient. The numerical evaluation of such geometric quantities requires robust discretization schemes \cite{Kalitkin1978}.

\section{The Inverse Problem}
\label{sec:inverse_problem}

\subsection{Periodic front and observational data}
Inverse problems for partial differential equations are classically addressed within the framework of regularization theory \cite{Tikhonov1963}. In this section, we restrict our attention to a class of practically important problems in which the front surface is periodic in the spatial coordinates \(x\) and \(y\):
\begin{equation}
	f(u,x+L_x,y+L_y) = f(u,x,y), \quad u(x+L_x,y+L_y,z,t) = u(x,y,z,t).
	\label{eq:periodicity}
\end{equation}
We seek a solution in which the contrast structure and the front surface translate as a rigid body along the \(z\)-axis with constant velocity \(W_{\text{solid}}\) (also referred to as the rigid-body propagation velocity):
\begin{equation}
	u(x,y,z,t) = v(x,y,z - W_{\text{solid}}t), \quad z(x,y,t) = Z(x,y) + W_{\text{solid}}\,t.
	\label{eq:front_translation}
\end{equation}
The unit normal to the surface \(Z(x,y)\) and its mean curvature are given by
\begin{equation}
	\vec n = \frac{(-Z_x,\,-Z_y,\,1)}{\sqrt{1+|\nabla Z|^2}}, \quad 
	\Omega = \frac{(1+Z_y^2)Z_{xx} - 2Z_x Z_y Z_{xy} + (1+Z_x^2)Z_{yy}}{2(1+Z_x^2+Z_y^2)^{3/2}}.
	\label{eq:curvature}
\end{equation}
The normal velocity \(W_n\) and the vertical (rigid-body) velocity \(W_{\text{solid}}\) are related by \(W_n = W_{\text{solid}}/\sqrt{1+|\nabla Z|^2}\). Substituting this relation into \eqref{eq:normal_velocity} yields the governing equation linking the front geometry to the imbalance drift velocity. In this periodic front setting, we assume \(\vec V_1 = 0\) so that the advection term vanishes, and \(W_{\text{disb}}\) depends only on \(x\) and \(y\):
\begin{equation}
	W_{\text{disb}}(x,y) = \frac{W_{\text{solid}}}{\sqrt{1+|\nabla Z|^2}} + 2\kappa \Omega(x,y),
	\label{eq:main_inverse}
\end{equation}
where \(z_1(x,y)\) and \(z_2(x,y)\) denote the true front positions at \(t_a\) and \(t_b\), respectively. Suppose the front position is measured at two instants \(t_a\) and \(t_b\). Because transport processes in porous media and biological systems share similar front dynamics \cite{Bear2013, Murray2002, Marchuk2011}, in practice, \(W_{\text{solid}}\) is estimated from the noisy data \(\hat z_1, \hat z_2\) by
\begin{equation}
	\hat W_{\text{solid}} = \frac{\langle \hat z_2(x,y) - \hat z_1(x,y) \rangle}{t_b - t_a},
	\label{eq:solid_speed}
\end{equation}
where \(\langle \cdot \rangle\) denotes spatial averaging over the grid. The measurements are available on a grid \(\omega = \{(x_i, y_j)\}\) and are corrupted by additive noise \(\mathcal{N}(0,\sigma^2)\), so that \(\hat z_1 = z_1 + R_1\) and \(\hat z_2 = z_2 + R_2\).

\subsection{Explicit inverse operator and ill-posedness}
Let \(A: W_{\text{disb}} \mapsto Z\) denote the forward operator. The inverse problem is to reconstruct \(W_{\text{disb}}\) from noisy observations, formally written as \(A^{-1}(Z^{\delta}) = W_{\text{disb}}(x,y)\), where \(Z^{\delta}\) denotes the reconstructed front position obtained from the noisy observations \(\hat z_1\) and \(\hat z_2\):
\begin{equation}
	Z^{\delta}(x,y) = \hat z_1(x,y) - \hat W_{\text{solid}} t_a.
	\label{eq:z_delta}
\end{equation}

Substituting numerically computed derivatives of the noisy data into \eqref{eq:main_inverse} yields the explicit inverse operator. For brevity, we write \(\hat Z = Z^{\delta}\), and all hatted quantities are computed from this reconstructed surface:
\begin{equation}
	\hat W_{\text{disb}}(x,y) = \frac{\hat W_{\text{solid}}}{\sqrt{1+\hat Z_x^2+\hat Z_y^2}} 
	+ 2\kappa\,\frac{(1+\hat Z_y^2)\hat Z_{xx} - 2\hat Z_x\hat Z_y\hat Z_{xy} + (1+\hat Z_x^2)\hat Z_{yy}}{(1+\hat Z_x^2+\hat Z_y^2)^{3/2}}.
	\label{eq:explicit_inverse}
\end{equation}

This problem is \emph{ill-posed} in the sense of Tikhonov. The inverse operator \(A^{-1}\) involves first- and second-order numerical differentiation of the data (\(Z_x, \ldots, Z_{yy}\)). If the noise level is \(\delta\), the errors in computing the first and second derivatives are of order \(O(\delta/h)\) and \(O(\delta/h^2)\), respectively \cite{Ivanov1966}, where \(h\) is the grid spacing. As \(h \to 0\), high-frequency noise is amplified without bound. Moreover, distinct functions \(W_{\text{disb}}\) may produce nearly indistinguishable front motions, suggesting that the inverse operator is not stably invertible and may fail to be injective without additional constraints. While recent data-driven approaches, such as physics-informed neural networks \cite{Raissi2019}, have shown promise for solving inverse problems, they often require extensive training data. A robust model-based regularization strategy is therefore required.

\section{Regularization Strategy and Numerical Experiments}
\label{sec:regularization}

\subsection{Two-stage TV+ADMM algorithm}
\label{subsec:tv_admm}

To mitigate the severe noise amplification caused by the inverse operator \eqref{eq:explicit_inverse}, we adopt a two-stage regularization strategy.

In the first stage, we perform TV-regularized smoothing to compute the geometric derivatives stably. The noisy observations $\hat z_1$ and $\hat z_2$ are smoothed by minimizing the following edge-preserving TV functional:
\begin{equation}
	g = \arg\min_{g \in BV(\Omega)} \left\{ 
	\alpha \int_\Omega |\nabla g|\,dx\,dy 
	+ \frac{1}{2}\int_\Omega |g - z_{\text{obs}}|^2\,dx\,dy 
	\right\},
	\label{eq:tv_denoise}
\end{equation}
where $\alpha > 0$ is the smoothing parameter and $z_{\text{obs}}$ denotes the noisy surface data. The primal--dual Chambolle--Pock algorithm is employed to minimize this functional, and the required derivatives are then computed using central differences. Unlike traditional regularization techniques for parabolic inverse source problems that often suppress high-frequency details along with noise \cite{Umbricht2024}, this edge-preserving smoothing allows for accurate geometric derivative computation. As demonstrated in recent studies on TV regularization \cite{Fan2025} and stability analysis of data-driven solutions \cite{Zhang2023}, such edge-preserving techniques are particularly effective for recovering piecewise-constant structures from noisy data.

In the second stage, \(W_{\text{disb}}\) is reconstructed via ADMM. Based on the smoothed surface \(\hat Z = Z^{\delta}\), the intermediate observation \(b(x,y)\) is computed as
\begin{equation}
	b(x,y) = \frac{\hat W_{\text{solid}}}{\sqrt{1+|\nabla \hat Z|^2}} 
	+ 2\kappa \hat{\Omega}(x,y),
	\label{eq:b_value}
\end{equation}
where \(\hat W_{\text{solid}}\) is given by \eqref{eq:solid_speed} and \(\hat{\Omega}\) is the mean curvature computed from \(\hat Z\). Here \(b(x,y)\) denotes the pointwise approximation of \(W_{\text{disb}}\) obtained by substituting the reconstructed surface \(\hat Z\) and the estimated rigid-body velocity \(\hat W_{\text{solid}}\) into \eqref{eq:main_inverse}.

To reconstruct \(W_{\text{disb}}\), we solve the TV-regularized problem
\begin{equation}
	J[W] = \frac{1}{2}\|W - b\|_{L^2(\Omega)}^2 
	+ \lambda \int_\Omega |\nabla W|\,dx\,dy,
	\label{eq:target_functional}
\end{equation}
where $\lambda > 0$ is the regularization parameter. Introducing an auxiliary variable \(P = W\), the ADMM iterations are given by
\begin{subequations}
	\label{eq:admm}
	\begin{align}
		W^{(k+1)} &= \frac{b + \rho(P^{(k)} - U^{(k)})}{1+\rho}, \\
		P^{(k+1)} &= \arg\min_P \left\{ \lambda\|\nabla P\|_{L^1} + \frac{\rho}{2}\|W^{(k+1)} - P + U^{(k)}\|^2_{L^2(\Omega)} \right\}, \\
		U^{(k+1)} &= U^{(k)} + (W^{(k+1)} - P^{(k+1)}),
	\end{align}
\end{subequations}
where \(U\) is the scaled dual variable associated with the constraint \(W = P\), and \(\rho > 0\) is the ADMM penalty parameter. The \(P\)-subproblem is solved using the Chambolle--Pock algorithm with parameter \(\lambda/\rho\). The iterations are terminated when the relative change satisfies
\begin{equation}
	\frac{\|W^{(k+1)} - W^{(k)}\|_{L^2(\Omega)}}{\|W^{(k)}\|_{L^2(\Omega)}} < \varepsilon_{\text{tol}}.
	\label{eq:admm_stop}
\end{equation}
This joint state-parameter estimation framework has also been recently applied to other RAD-type PDEs \cite{Alonzo2025}.

Compared with recent ADMM-based numerical schemes for geometric inverse problems \cite{Rabago2024}, this tailored combination of TV smoothing and ADMM is specifically designed to suppress the severe amplification of high-frequency noise arising from the second-order numerical differentiation in \eqref{eq:explicit_inverse}.

\subsection{Synthetic examples and discussion}
To verify the proposed method, we consider a synthetic example with a known exact solution. The true imbalance drift velocity and the initial front surface are defined as
\begin{equation}
	W_{\text{disb}}^{\text{true}}(x,y) = 0.5 + 0.2\sin x\cos y,
	\label{eq:w_true}
\end{equation}
\begin{equation}
	Z_1(x,y) = b_{\text{amp}}\frac{1+\cos x}{2}\frac{1+\cos y}{2},\quad b_{\text{amp}} = 0.8.
	\label{eq:z1}
\end{equation}
Substituting \eqref{eq:w_true} and \eqref{eq:z1} into the front dynamics equation yields the exact surface \(Z_2(x,y)\) at \(t_b - t_a = 0.1\). Gaussian noise with levels \(\sigma = 2.5\%\), \(5\%\), and \(10\%\) is added to the data. The spatial discretization uses a \(64\times64\) grid, and the input data for the inverse problem are the noisy observations \(\hat z_1\) and \(\hat z_2\).

\subsection{Reconstruction results}
\begin{figure}[H]
	\centering
	
	% First group (2.5%)
	\begin{subfigure}{\textwidth}
		\centering
		\includegraphics[width=0.98\textwidth, trim=0 2cm 0 2cm, clip]{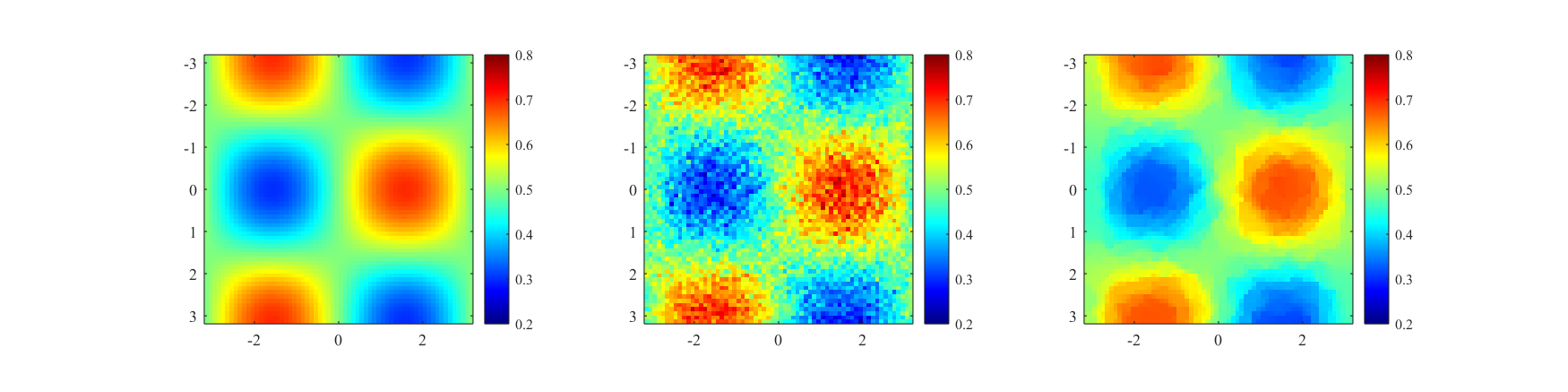}
		\caption{$\sigma = 2.5\%$, $\lambda = 0.05$, relative error $2.31\%$.}
		\label{fig:noise_2_5}
	\end{subfigure}
	
	\vspace{0.2cm}
	
	% Second group (5%)
	\begin{subfigure}{\textwidth}
		\centering
		\includegraphics[width=0.98\textwidth, trim=0 2cm 0 2cm, clip]{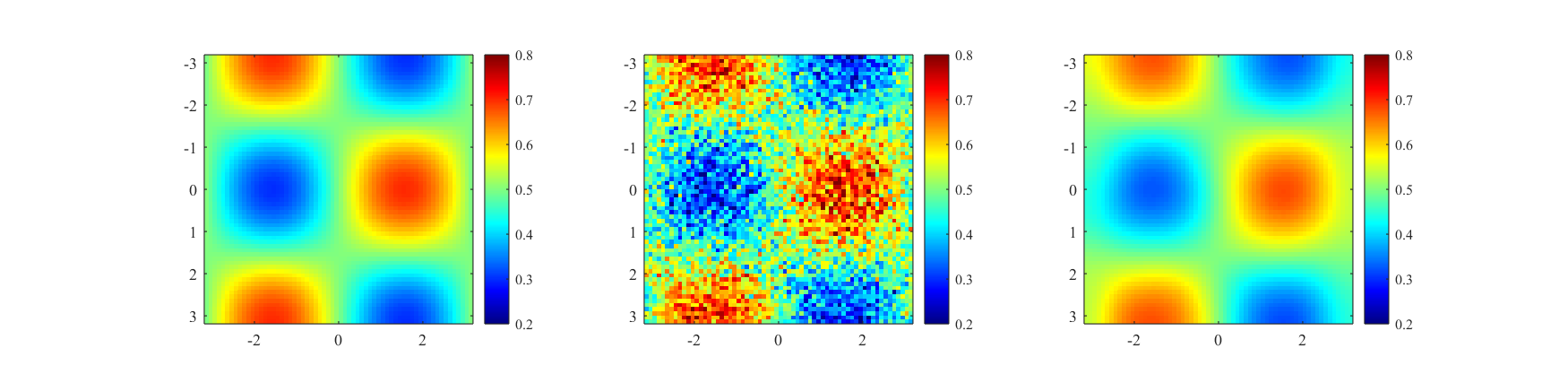}
		\caption{$\sigma = 5\%$, $\lambda = 0.3$, relative error $2.71\%$.}
		\label{fig:noise_5}
	\end{subfigure}
	
	\vspace{0.2cm}
	
	% Third group (10%)
	\begin{subfigure}{\textwidth}
		\centering
		\includegraphics[width=0.98\textwidth, trim=0 2cm 0 2cm, clip]{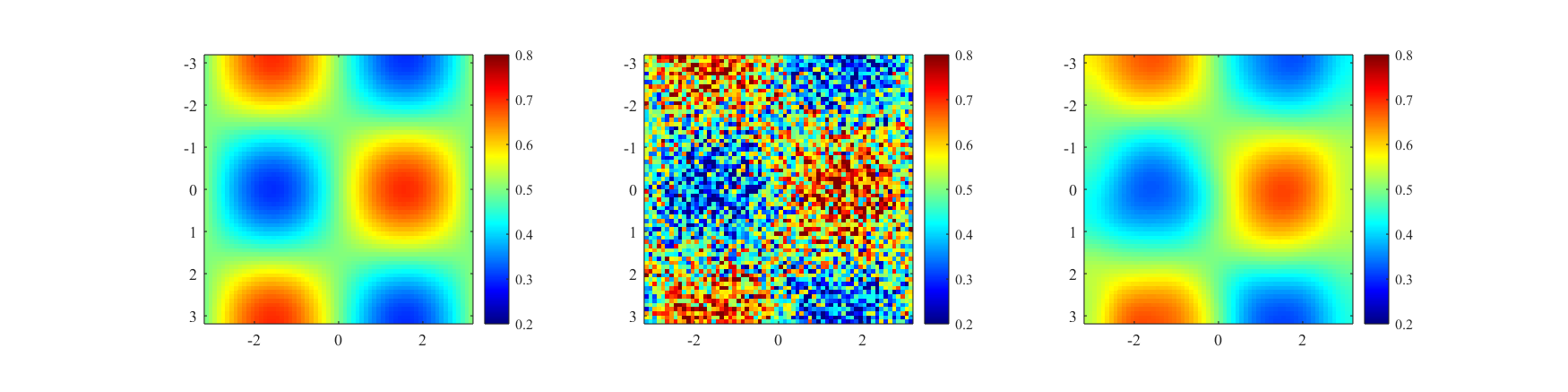}
		\caption{$\sigma = 10\%$, $\lambda = 0.4$, relative error $3.01\%$.}
		\label{fig:noise_10}
	\end{subfigure}
	
	\vspace{0.2cm}
	
	\caption{Reconstruction results at different noise levels. Each row shows, from left to right: (1) true distribution, (2) noisy observation \(b(x,y)\), and (3) reconstructed distribution.}
	\label{fig:all_results}
\end{figure}

Figure~\ref{fig:all_results} shows the reconstruction results for the spatially inhomogeneous imbalance drift velocity \(W_{\text{disb}}(x,y)\) obtained by the proposed TV+ADMM method at three noise levels. Each row displays, from left to right, the true distribution, the noisy observation \(b(x,y)\), and the reconstructed distribution. The corresponding regularization parameters and relative reconstruction errors are reported in the subfigure captions.

As the noise level increases, the selected regularization parameter $\lambda$ increases accordingly ($\lambda = 0.05$, $0.3$, and $0.4$ for $\sigma = 2.5\%$, $5\%$, and $10\%$, respectively). This behavior is expected, since stronger noise requires stronger regularization. Despite a fourfold increase in the noise level, the relative reconstruction error increases only from $2.31\%$ to $3.01\%$, indicating that the reconstruction remains accurate even under $10\%$ noise.

\vspace{0.3cm}
\noindent \textbf{Engineering relevance.} The robust reconstruction performance under severe noise conditions demonstrates that the proposed TV+ADMM framework is well suited for practical engineering diagnostics. Unlike traditional regularization techniques that often suppress high-frequency details along with noise \cite{Umbricht2024}, the edge-preserving property of our TV regularization ensures the accurate computation of geometric derivatives from raw optical data. This is particularly relevant for liquid rocket engine chambers, where optical measurements of periodic flame fronts inevitably contain high-frequency pixel noise \cite{Born1999}. Similar challenges arise in large-scale environmental transport phenomena, such as the propagation of forest fire fronts \cite{Dorrer2008}. Consequently, the proposed method reliably reconstructs the local combustion velocities \(W_{\text{disb}}\) from such noisy data, providing a robust mathematical tool for analyzing high-frequency combustion instabilities.

\section{Conclusion}
\label{sec:conclusion}

In this paper, we have studied an inverse coefficient problem for the three-dimensional reaction--advection--diffusion equation with a doubly periodic front. By employing asymptotic analysis and the periodicity condition, the original three-dimensional problem is reduced to a two-dimensional one, yielding a front evolution equation in the form of a Hamilton--Jacobi equation. This equation directly relates the observed front geometry to the spatially inhomogeneous imbalance drift velocity.

To overcome the severe ill-posedness caused by the numerical differentiation inherent in the inverse operator, we developed a two-stage regularization strategy that combines edge-preserving TV smoothing with ADMM-based reconstruction. Numerical experiments demonstrated that the proposed method can stably reconstruct the spatially inhomogeneous imbalance drift velocity and maintain high accuracy even at a $10\%$ noise level. The proposed inversion framework thus provides a reliable mathematical tool for practical engineering diagnostics. In particular, it is well suited for analyzing periodic flame fronts in liquid rocket engine chambers, where local flame displacement speeds must be inferred from noisy optical observations.

Future work will focus on relaxing the strict periodicity assumption, extending the proposed framework to real experimental data from combustion diagnostics, and studying the automatic selection of the regularization parameters \(\alpha\) and \(\lambda\).

\section*{Acknowledgments}
The authors are grateful to Prof. D.V. Lukyanenko and Prof. A.S. Leonov for their valuable comments, insightful discussions, and helpful suggestions during the preparation of this manuscript, which significantly improved the quality of the paper.

\end{document}